\documentclass[12pt,a4paper]{article}
\usepackage{amsmath,amssymb,amsfonts}
\usepackage[latin1]{inputenc}

\def\Bbb{\mathbb}

\title{\bf The variance of the digits of $1/p$ in the general case}

\author{Kurt Girstmair}

\date{}

\makeatletter
\let\@@maketitle=\maketitle
\def\maketitle{\def\thispagestyle##1{\relax}\@@maketitle}
\makeatother
\newtheorem{theorem}{Theorem}

\newtheorem{lemma}{Lemma}

\def\BE{\begin{equation}}
\def\EE{\end{equation}}
\def\BD{\begin{displaymath}}
\def\ED{\end{displaymath}}
\def\BA{\begin{array}}
\def\EA{\end{array}}
\def\BEA{\begin{eqnarray*}}
\def\EEA{\end{eqnarray*}}
\def\BI{\bibitem}

\def\Z{\Bbb Z}
\def\Q{\Bbb Q}

\def\phi{\varphi}

\def\MB{\mbox}
\def\LD{\ldots}
\def\OV{\overline}

\def\WH{\widehat}

\def\sminus{\smallsetminus}
\def\DIV{\,|\,}
\def\NDIV{\, \nmid \,}

\def\BQ{``}
\def\EQ{'' }

\def\MN{\medskip\noindent}
\def\STOP{\hfill$\Box$}

\def\BPS{B_{\psi}}
\def\BPSB{B_{\OV{\psi}}}

\newcommand{\btop}[2]{\genfrac{}{}{0pt}{1}{#1}{#2}}

\def\LS#1#2{ \left( \frac{#1}{#2} \right) }

\def\BCHR{B_{\chi_r}}
\def\BCHRPS{B_{\chi_r\psi}}
\def\BPSB{B_{\OV{\psi}}}
\def\QR{\Q^{(r)}}
\def\IBK{I_{b,k}}
\def\IDJ{I_{d,j}}

\begin{document}
\maketitle
\normalsize

\begin{abstract}

Let $p\ge 3$ be a prime and $b\ge 2$ an integer such that $p$ does not divide $b$. Then $1/p$ has a purely periodic digit expansion with respect to the base $b$. The 
(smallest possible) length $l$ of a period
is the (multiplicative) order of $b$ mod $p$. In the cases $l=p-1$, $l=(p-1)/2$, and, more generally, $l=(p-1)/2^e$, formulas for the variance of the digits of a period were given previously.
These formulas involved Dedekind sums, class numbers of imaginary quadratic number fields, and generalized Bernoulli numbers.
In the present paper we develop a theory of this kind for $l=(p-1)/m$, $m\ge 1$, which
covers all possible cases.

\end{abstract}

\section*{1. Introduction and results}

Let $p\ge 3$ be a prime, $b\ge 2$ an integer such that $p\NDIV b$.
Then
\BE
\label{1.1}
  \frac 1p=\sum_{j=1}^{\infty}c_jb^{-j},
\EE
where the numbers $c_j\in\{0,1,\LD,b-1\}$ are the {\em digits} of $1/p$ with respect to the base $b$. It is well-known that the sequence of the digits is purely periodic and
that $(c_1,\LD,c_l)$ is a period, $l$ being the (multiplicative) order of $b$ mod $p$; see \cite{Gi1} and the following text.

Let $S$ and $T$ denote the sums
\BE
\label{1.2}
  S=\sum_{j=1}^l c_j,\: T=\sum_{j=1}^l c_j^2.
\EE
Hence the mean value of the digits $c_1,\LD,c_l$ is $S/l$.
The variance of this sequence is
\BE
\label{1.2.0}
 \sigma^2=\frac{T}{l}-\frac{S^2}{l^2}.
\EE
In the paper \cite{Gi2} we determined $\sigma^2$ in the case $l=p-1$.
Indeed, in this case we obtained
\BD
\sigma^2=\frac{2bs(p,b)}{p-1}+\frac{(b-1)(bp-3b+p+3)}{12(p-1)},
\ED
where
\BE
\label{1.2.1}
  s(p,b)=\sum_{k=1}^{b-1}((k/b))((pk/b))
\EE
is the classical Dedekind sum; for its definition see \cite[Eq. (1)]{RaGr}.

In the paper \cite{Gi3} we determined the variance of the sequence $c_1,\LD,c_l$ in the case $l=(p-1)/2$.
This result was generalized to $l=(p-1)/2^e$, $e\ge 1$, in the paper \cite{Gi4}.
In the present paper we settle the general case $l=(p-1)/m$, $m\ge 1$.

For an integer $k$ let $(k)_p$ denote the integer $j\in\{0,\LD,p-1\}$ that satisfies $j\equiv k$ mod $p$. Then the digit $c_j$ of the identity (\ref{1.1}) is given by
\BE
\label{1.4.1}
  c_j=\frac{b(b^{j-1})_p-(b^j)_p}p, \: j\ge 1;
\EE
see \cite{Gi1}. Thereby, we see that
the sequence of the digits is periodic and that $(c_1,\LD,c_l)$ is a period, $l$ being the (multiplicative) order of $b$ mod $p$.

Our first result concerns the sum $S$ defined by (\ref{1.2}).
The computation of $S$ is easy if $l$ is even. Indeed, since $l$ is the order
of $b$ mod p, we have
\BD
  b^{l/2}\equiv -1 \MB{ mod } p.
\ED
Because $(b^{l/2+j})_p=p-(b^j)_p$, Eq. (\ref{1.4.1}) shows $c_{{l/2}+j}=b-1-c_j$, and, accordingly
\BD
  S=\sum_{j=1}^{l/2}(b-1)=\frac{b-1}2\cdot l.
\ED
The first case with an odd length $l$ was settled in the paper \cite{Gi1}, namely, $l=(p-1)/2$, $p\equiv 3$ mod 4.
Indeed, in this case we have, for $p>3$,
\BD
 S=\frac{b-1}2\cdot l-\frac{b-1}2\cdot h,
\ED
where $h$ is the class number of $\Q(\sqrt{-p})$.
In the paper \cite{Gi2}, this result was generalized to the case $l=(p-1)/2^e$, $l$ odd.
In the present paper we consider the general case of an odd divisor $l$ of $p-1$. We write $l=(p-1)/m$, where $m$ divides $p-1$. 

Let $d$ be a positive integer. Then $X_d$ denotes the set of Dirichlet characters mod $d$. The subsets of even and odd characters are denoted by $X_d^+$ and $X_d^-$, respectively.
Let
\BD
  B_{\chi}=\frac 1d\sum_{n=1}^{p-1}n\chi(n)
\ED
be the generalized Bernoulli number (of order $1$) belonging to $\chi$.
If $\chi\in X_d^+$ is not the principal character, then $B_{\chi}=0$.
A particular case is $B_{\chi}$ for $\chi\in X_p$.

In what follows we select, for each divisor $r$ of $m$, a character $\chi_r \in X_p$ of the order $r$.
Then the values of $\chi_r$ lie in the $r$th cyclotomic field $\QR$.
By $T_{r/1}$ we denote the trace map
\BD
 T_{r/1}:\QR\to \Q: x\mapsto\sum_{\sigma}\sigma(x),
\ED
where $\sigma$ runs through all Galois automorphisms of $\QR$ over $\Q$.

\begin{theorem} 
\label{t1}

Let the odd number $l$ be the order of $b$ mod $p$, $l=(p-1)/m$. Let $\chi_m$ be a Dirichlet character mod p of order $m$.
Then the sum $S$ of the digits $c_1,\LD,c_l$ of $1/p$
takes the value
\BD
   S=\frac{b-1}2\cdot l +\frac{b-1}2E,
\ED
where $E$ is given by
\BD
  E=\frac 2m\sum_{\btop{r\DIV m}{m/r\:{ odd}}}T_{r/1}(B_{\chi_r}).
\ED

\end{theorem} 

\MN
{\em Remark.} The proof of Lemma \ref{l1} will show that $E$ can be written
\BD
   E=\frac 2m\sum_{\btop{j=1}{j\:{ odd}}}^{m-1}B_{\chi_m^j}.
\ED
Upper bounds for generalized Bernoulli numbers are known, such as
$|B_{\chi}|\le \sqrt p\log p$ for all odd characters $\chi$ mod $p$; see \cite[Lemma 4.8, Th. 4.9]{Wa} and \cite[Lemma 8.5]{Na}.
Thereby, the above identity gives
\BD
|E|\le \sqrt p\log p.
\ED
Under the Generalized Riemann Hypothesis the sharper asymptotic estimate
\BD
   |B_{\chi}|\ll \sqrt p\log \log p
\ED
holds --- and there exist effective versions of this estimate; see \cite{La}. We will also show $E\ne 0$.

\MN
{\em Example.} Let $b=10$ and $m=12$. The first three primes $p$ such that $l=(p-1)/12$ is odd and $10$ has the order $l$ mod $p$  are $p=37$, $613$, $733$.
We consider the case $p=613$.
Here $l=51$. The divisors $r$ of $m$ such that $m/r$ is odd, are $r=12$ and $r=4$.
Since $2$ is a primitive root mod $p$, we define $\chi_{12}$ by $\chi_{12}(2)=e^{\pi i/6}=(\sqrt 3 +i)/2$ and put $\chi_4=\chi_{12}^3$.
This gives
\BD
 B_{\chi_{12}}=-(4+\sqrt 3)-(5+4\sqrt 3)i,\: T_{12/1}(B_{\chi_{12}})=-16,\: B_{\chi_4}=-7-i,\:T_{4/1}(B_{\chi_{4}})=-14.
\ED
We obtain $E=-30/6=-5$ and $S=9\cdot 51/2+9\cdot(-5)/2=207$.

\MN
For $\chi\in X_p$  and $\psi\in X_d$  the Dirichlet character $\chi\psi\in X_{pd}$ is defined by $\chi\psi(n)=\chi(n)\psi(n)$. The corresponding Bernoulli number
is
\BD
  B_{\chi\psi}=\frac 1{dp}\sum_{n=1}^{dp-1}n\chi\psi(n).
\ED

We use a bar to denote complex conjugation, for example $\OV{\psi}$ for the complex conjugate of the character $\psi$.
Recall that $s(p,b)$ is the classical Dedekind sum; see (\ref{1.2.1}). As usual, $\phi(\LD)$ denotes Euler's function.

\begin{theorem} 
\label{t2}

Let $l=(p-1)/m$ be the order of $b$ mod $p$, and, as above, $\chi_r$ a Dirichlet character mod $p$ of order $r$, $r\DIV m$. The sum $T$ defined by {\rm (\ref{1.2})} takes the value
\BE
\label{1.4}
 T=T_1+\frac{2b}{m}\sum_{\btop{r\DIV m,\, r>1}{\chi_r\: even}}T_{r/1}\left(\sum_{d\DIV b}\frac{\OV{\chi}_r(d)}{\phi(d)}\sum_{\psi\in X_d^-}\OV{\psi}(p)\BCHRPS\BPSB\right)+
 \frac{(b-1)^2}{m}\sum_{\btop{r\DIV m}{\chi_r\: odd}}T_{r/1}(B_{\chi_r}),
\EE
where
\BE
\label{1.6}
 T_1=\frac{2bs(p,b)}{m}+\frac{(b-1)(2bp-p-3b+3)}{6m}.
\EE

\end{theorem} 

\MN
{\em Remarks.}
1. Let $\chi\in X_p^+$. If $\psi\in X_d^-$, $d\DIV b$, is a primitive character, then $B_{\chi\psi}$ and $\BPSB$ do not vanish.
If $\psi$ is imprimitive, let $\psi'$ be the primitive character mod $f$, $f\DIV d$, that induces $\psi$.
Then
\BE
\label{1.8}
 \BPS=\prod_{q\DIV d}(1-\psi'(q))B_{\psi'} \MB{ and } B_{\chi\psi}=\prod_{q\DIV d}(1-\chi\psi'(q))B_{\chi\psi'},
\EE
where $q$ runs through the prime divisors of $d$; see \cite[p. 274]{Sz}. In this case the Bernoulli numbers $B_{\chi\psi}$ and $\BPSB$ may vanish.

2. Since $m$ is an arbitrary divisor of $p-1$, all possible cases are covered. However, the most interesting cases concern large primes $p$ for given numbers $b$ and $m$.
In this situation, the set of primes $p$ such that $b$ has the order $(p-1)/m$ mod $p$ has a positive natural density in many cases,
provided that the Generalized Riemann Hypothesis holds. Indeed, this is always true
if $b$ is square-free; see \cite{Mo}. For instance, if $b=10$ and $m=12$, this density is $29A/855$, where $A$ is Artin's constant
\BD
  A=\prod_q\left(1-\frac 1{q(q-1)}\right)=0.3739558\ldots,
\ED
$q$ running through all primes.

3. Connections between digits and class number factors (i.e., Bernoulli numbers or their products) have been investigated in several papers; see, for instance, \cite{Gi1, Hi, MuTh, ChKr, Mi, PuSa}.

\section*{2. A special case}

In this section we consider the case $m=12$ for $b=10$. In addition, we assume that $\chi_m$ is odd, i.e., $p\equiv 13$ mod $24$.
From Eq. (\ref{1.6}) we obtain
\BD
 T_1=5s(p,10)/3+(19p-27)/8.
\ED
The even characters $\chi_r$, $r\DIV m$, $r>1$, are $\chi_2$, $\chi_3$, and $\chi_6$, whereas the respective odd characters are $\chi_{4}$ and $\chi_{12}$.
For $r\in\{2,3,6\}$ we need the divisors $d$ of $10$ such that $X_d^-$ is not empty. These divisors are $d=5,10$. We have $X_5^-=\{\psi_5,\OV{\psi_5}\}$, where
$\psi_5$ is defined by $\psi_5(2)=i$. The set $X_{10}^-$ consists of the characters $\WH{\psi_5}$ and $\WH{\OV{\psi_5}}$ induced by $\psi_5$ and $\OV{\psi_5}$, respectively.
Moreover,
\BD
 B_{\psi_5}=(-3-i)/5, B_{\OV{\psi_5}}=(-3+i)/5, B_{\WH{\psi_5}}=(1-i)B_{\psi_5},\: \MB{ and }\:B_{\WH{\OV{\psi_5}}}=(1+i)B_{\OV{\psi_5}};
\ED
see Eqs.  (\ref{1.8}). For $r\in\{2,3,6\}$ the contribution of $T_{r/1}$ in Eq. (\ref{1.4}) amounts to
\BEA
  T_r=&& T_{r/1}\left(\frac {1}{20} B_{\chi_r\psi_5}\OV{\psi_5}(p)(-3+i)\left(\OV{\chi_r(5)}+\OV{\chi_r(10)}(1-\chi_r(2)i)(1+i)\right)+\right.\\
 &&\left.\frac {1}{20} B_{\chi_r\OV{\psi_5}}\psi_5(p)(-3-i)\left(\OV{\chi_r(5)}+\OV{\chi_r(10)}(1+\chi_r(2)i)(1-i)\right)\right).
\EEA
For $r\in\{4,6\}$ this contribution is
\BD
 T_r=T_{r/1}(B_{\chi_r}).
\ED
Hence Eq. (\ref{1.4}) takes the form
\BD
  T=T_1+\frac{5}{3}(T_2+T_3+T_6)+\frac{27}{4}(T_4+T_{12}).
\ED

\MN
{\em Example.}
As above, we consider the case $p=613$. Here $s(p,10)=0$, and so $T_1=2905/2$. Moreover, $\chi_2$ is the Legendre symbol $\LS{-}{p}$. We obtain $B_{\chi_2\psi_5}=10-8i$,
$B_{\chi_2\OV{\psi_5}}=10+8i$ and $T_2=39/5$. The smallest primitive root mod $p$ is $2$. Therefore, we can define $\chi_3$ by $\chi_3(2)=(-1+\sqrt 3 i)/2$.
We obtain $B_{\chi_3\psi_5}=-13+6\sqrt3+(-2+7\sqrt 3)i$, $B_{\chi_3\OV{\psi_5}}=-13-6\sqrt3+(2+7\sqrt 3)i$. The number $T_3$ takes the form
$T_3=T_{3/1}((72+100\sqrt 3i)/20)=36/5$. In the same way, we obtain $B_{\chi_6\psi_5}=-11+6\sqrt 3+(10+3\sqrt 3)i$, $B_{\chi_6\OV{\psi_5}}=-11-6\sqrt 3+(-10+3\sqrt 3)i$, and
$T_6=T_{6/1}((276+24\sqrt 3i)/20)=138/5$. Furthermore, we define $\chi_4$ by $\chi_4(2)=i$ and obtain $B_{\chi_4}=-7-i$ and $T_4=-14$. Finally, we define $\chi_{12}$ by $\chi_{12}(2)=(\sqrt 3+i)/2$.
We get $B_{\chi_{12}}=-4-\sqrt 3+(-5-4\sqrt 3)i$ and $T_{12}=-16$.
Altogether, $T=1321$.

\section*{3. Proofs}

The proofs of Theorems \ref{t1} and \ref{t2} are based on the following lemma.

\begin{lemma} 
\label{l1}
Let $n\in\{1,\LD,p-1\}$ and $\chi_r$, $r\DIV m$, be as above.

\rm{(a)} If $m$ is even, then
\BE
\label{3.0}
  \sum_{\btop{r\DIV m}{m/r\: odd}}T_{r/1}(\chi_r(n))=\begin{cases} \frac m2\chi_m(n)  & \MB{if } \chi_m(n)=\pm 1;\\
                                                 0 & \MB{otherwise.}
                                   \end{cases}
\EE

\rm{(b)} For an arbitrary $m$ we have
\BE
\label{3.1}
  \sum_{r\DIV m}T_{r/1}(\chi_r(n))=\begin{cases} m & \MB{if } \chi_m(n)=1;\\
                                                 0 & \MB{otherwise.}
                                   \end{cases}
\EE
\end{lemma} 

\MN
{\em Proof.} We prove only assertion (a) since the proof of (b) is similar, but simpler. Let $\zeta=\chi_m(n)$.
Then
\BE
\label{3.1.1}
 \sum_{\btop{j=0}{j\: odd}}^{m-1}\zeta^j= \sum_{\btop{r\DIV m}{r\: odd}}\sum_{\btop{j=0}{(j,m)=r}}^{m-1}\zeta^j
\EE
since for an odd number $j$ we have that $(j,m)$ is odd, and, conversely, if $(j,m)$ is odd, $j$ must be odd because $m$ is even.
If we write $j=rk$, we obtain that this sum equals
\BD
  \sum_{\btop{r\DIV m}{r\: odd}}\sum_{\btop{k=0}{(k,m/r)=1}}^{m/r-1}\zeta^{rk}=\sum_{\btop{r\DIV m}{r\: odd}}T_{\frac mr/1}(\zeta^r)=\sum_{\btop{r\DIV m}{m/r\: odd}}T_{r/1}(\zeta^{m/r}).
\ED
The last sum, however, equals the sum of Eq. (\ref{3.0}) since we may assume that $\chi_r=\chi_m^{m/r}$ for $r\DIV m$, which is due to the fact that
any two characters of order $r$ are $\Q$-conjugate and that the trace is the same for conjugate character values.

Hence it suffices to show that the left-hand side of Eq. (\ref{3.1.1}) takes the value $\frac m2\zeta$, if $\zeta=\pm 1$, and $0$, otherwise.
Indeed, if $\zeta=\pm 1$ then
\BD
  \sum_{\btop{j=0}{j\: odd}}^{m-1}\zeta^j=\sum_{\btop{j=0}{j\: odd}}^{m-1}\zeta=\frac m2\zeta.
\ED
If $\zeta\ne\pm 1$, then
\BD
  \sum_{\btop{j=0}{j\: odd}}^{m-1}\zeta^j=\sum_{j=0}^{m-1}\zeta^j-\sum_{j=0}^{m/2-1}\zeta^{2j}.
\ED
Here both sums on the right-hand side vanish.
\STOP

\MN
{\em Proof of Theorem \rm{\ref{t1}}}.
Observe that the numbers $(b^j)_p$, $j=1,\LD,l$, just run through the set of integers $n\in\{1,\LD,p-1\}$ with $\chi_m(n)=1$.
Therefore, the identity  (\ref{1.4.1}) yields
\BD
  S=\frac bp\sum_{\btop{n=1}{\chi_m(n)=1}}^{p-1}n-\frac 1p\sum_{\btop{n=1}{\chi_m(n)=1}}^{p-1}(bn)_p.
\ED
Since the numbers $(bn)_p$ of the second sum run through the same set, we obtain
\BE
\label{2.2}
 S=\frac{b-1}p\sum_{\btop{n=1}{\chi_m(n)=1}}^{p-1}n.
\EE
Because $l$ is odd, $m$ must be even and $\chi_m$ is an odd character.
Now we decompose the right-hand side of (\ref{2.2}) in the following way.
We have $\chi_m(n)=\pm 1$ if, and only if, $\chi_m^2(n)=1$. However, $\chi_m^2$ is an even character, hence
\BD
  \chi_m^2(n)=\chi_m^2(p-n), \: n=1,\LD,p-1.
\ED
This gives
\BD
  \sum_{\btop{n=1}{\chi_m^2(n)=1}}^{p-1}n=\sum_{\btop{n=1}{\chi_m^2(n)=1}}^{(p-1)/2}(n+p-n)=p\cdot|\{n;1\le n\le(p-1)/2,\chi_m^2(n)=1\}|.
\ED
But the intervals $(0,p/2)$ and $(p/2,p)$ contain the same number of integers $n$ with $\chi_m^2(n)=1$. Since
$|\{n;1\le k\le p-1,\chi_m^2(n)=1\}|=2(p-1)/m$, we obtain
\BE
\label{2.4}
  \sum_{\btop{n=1}{\chi_m^2(n)=1}}^{p-1}n=\frac{p(p-1)}{m}=p\cdot l.
\EE
We use the obvious identity
\BD
  \sum_{\btop{n=1}{\chi_m(n)=1}}^{p-1}n=\frac 12\left(\sum_{\btop{n=1}{\chi_m^2(n)=1}}^{p-1}n+
  \sum_{\btop{n=1}{\chi_m^2(n)=1}}^{p-1}n\chi_m(n)\right)
\ED
in order to obtain, from Eqs. (\ref{2.2}) and (\ref{2.4}),
\BE
\label{2.6}
 S=\frac{b-1}2\cdot l+\frac{b-1}2\cdot \frac 1p\sum_{\btop{n=1}{\chi_m^2(n)=1}}^{p-1}n\chi_m(n).
\EE
On the other hand,
\BD
\frac m2E=\sum_{\btop{r\DIV m}{m/r\: odd}}T_{r/1}(\BCHR)=\frac 1p\sum_{n=1}^{p-1}n\sum_{\btop{r\DIV m}{m/r\: odd}}T_{r/1}(\chi_r(n))=\frac{m}{2p}\sum_{\btop{n=1}{\chi_m^2(n)=1}}^{p-1}n\chi_m(n),
\ED
by Lemma \ref{l1}, (a). Together with Eq. (\ref{2.6}), this proves the theorem.
\STOP

\MN
{\em Remark.} By Eq. (\ref{2.4}),
\BD
  \sum_{\btop{n=1}{\chi_m^2(n)=1}}^{p-1}n\chi_m(n)\equiv p\cdot l\equiv 1 \MB{ mod }2.
\ED
In particular, $E\ne 0$.

\MN
We are going to prove Theorem \ref{t2} now.
For $k=0,\LD,b$, let
\BD
   I_{b,k}=\Z\cap(0,kp/b).
\ED
In particular, $I_{b,0}=\emptyset$ and $I_{b,b}=\{1,\LD,p-1\}$.

\MN
{\em Proof of Theorem \rm{\ref{t2}}.}
From (\ref{1.4.1}) we see that the digit $c_j$ equals $k\in\{0,1,\LD,b-1\}$ if, and only if, $(b^{j-1})_p\in I_{b,k+1}\sminus I_{b,k}$.
Since the numbers $(b^{j-1})_p$, $j=1,\LD,(p-1)/m,$ run through the $m$th powers mod $p$, we see that
the sum $T$ can be written
\BD
  T=\sum_{k=1}^{b-1}k^2\cdot|\{j; 1\le j\le (p-1)/m, c_j=k\}|=\sum_{k=1}^{b-1}k^2\cdot|\{n\in I_{b,k+1}\sminus I_{b,k};\chi_m(n)=1\}|.
\ED
The telescopical character of $T$ shows
\BE
\label{3.5}
  T=\frac{(b-1)^2}m-2\sum_{k=1}^{b-1} k u_{m,b,k} +\sum_{k=1}^{b-1}u_{m,b,k}
\EE
with
\BD
  u_{m,b,k}=|\{n\in I_{b,k}; \chi_m(n)=1\}|, \: k=1,\LD,b-1.
\ED
By Lemma \ref{l1} (b),
\BD
  u_{m,b,k}=\frac 1m\sum_{r\DIV m} T_{r/1}\left(\sum_{n\in \IBK} \chi_r(n)\right),
\ED
which we write as
\BD
  u_{m,b,k}=\frac 1m\sum_{\btop{r\DIV m}{r>1}} T_{r/1}\left(\sum_{n\in \IBK} \chi_r(n)\right)+\frac 1m |\IBK|.
\ED
Since $|\IBK|=\lfloor kp/b\rfloor$, we obtain
\BE
\label{3.14}
\sum_{k=1}^{b-1} k u_{m,b,k}=\frac 1m\sum_{\btop{r\DIV m}{r>1}} T_{r/1}\left(\sum_{k=1}^{b-1}k\sum_{n\in \IBK} \chi_r(n)\right)+\frac 1m\sum_{k=1}^{b-1}k\lfloor kp/b\rfloor.
\EE
Here the rightmost sum equals $C=-bs(p,b)+(b-1)(4bp-2p-3b)/12$; see Eq. (\ref{1.2.1}) and \cite[Eq. (39)]{RaGr}.
We have, for $r\DIV m$, $r>1$,
\BE
\label{3.16}
  \sum_{k=1}^{b-1}k\sum_{n\in \IBK} \chi_r(n)=\sum_{\btop{d\DIV b}{d>1}}\frac bd\sum_{\btop{j=1}{(j,d)=1}}^{d-1}j\sum_{n\in\IDJ}\chi_r(n).
\EE
From \cite[Eq. 6]{Sz} we obtain
\BE
\label{3.18}
  \sum_{n\in\IDJ}\chi_r(n)=\begin{cases}-\frac{\OV{\chi_r}(d)}{\phi(d)}\sum_{\psi\in X_d^-}\OV{\psi}(jp)\BCHRPS,        & \MB{if } \chi_r\in X_p^+;\\
                            \rule{0mm}{7mm}             -\BCHR+\frac{\OV{\chi_r}(d)}{\phi(d)}\sum_{\psi\in X_d^+}\OV{\psi}(jp)\BCHRPS, & \MB{if } \chi_r\in X_p^-.
                           \end{cases}
\EE
Now (\ref{3.14}), (\ref{3.16}), and (\ref{3.18}) yield
\begin{eqnarray}
\label{3.19}
    &&\sum_{k=1}^{b-1} k u_{m,b,k}=\frac 1m\sum_{\btop{d\DIV b}{d>1}}\frac bd\sum_{\btop{r\DIV m,\, r>1}{\chi_r\: even}}
                                        T_{r/1}\left(\sum_{\btop{j=1}{(j,d)=1}}^{d-1} -j\,\frac{\OV{\chi_r}(d)}{\phi(d)}\sum_{\psi\in X_d^-}\OV{\psi}(jp)\BCHRPS\right)+\nonumber\\
                                      &&\frac 1m\sum_{\btop{d\DIV b}{d>1}}\frac bd\sum_{\btop{r\DIV m,\, r>1}{\chi_r\: odd}}
                                        T_{r/1}\left(\sum_{\btop{j=1}{(j,d)=1}}^{d-1} j\left(-\BCHR+\frac{\OV{\chi_r}(d)}{\phi(d)}\sum_{\psi\in X_d^+}\OV{\psi}(jp)\BCHRPS)\right)\right) + \frac Cm.
\end{eqnarray}
In the first multiple sum on the right-hand side of Eq. (\ref{3.19}), the expression $T_{r/1}(\LD)$ becomes
\BE
\label{3.20}
  -\frac{d}{\phi(d)}T_{r/1}\left(\OV{\chi_r}(d)\sum_{\psi\in X_d^-}\OV{\psi}(p)\BCHRPS\BPSB\right).
\EE
In the second multiple sum on the right hand side of Eq. (\ref{3.19}),  the expression $T_{r/1}(\LD)$ becomes
\BD
  T_{r/1}\left(-\frac{d\,\phi(d)}{2}\BCHR+\frac{d\,\OV{\chi_r}(d)}{\phi(d)}\sum_{\psi\in X_d^+}\OV{\psi}(p)\BCHRPS\BPSB\right),
\ED
where we have used Ex. 16 in \cite[p. 48]{Ap}. Moreover, $\BPSB$ vanishes for all characters $\psi\in X_d^+$ except the principal character $\psi_{0,d}$ mod $d$, for which it takes the value $\phi(d)/2$.
Accordingly, the second multiple sum on the right-hand side of (\ref{3.19}) boils down to
\BE
\label{3.22}
-\frac {b(b-1)}{2}\sum_{\btop{r\DIV m,\, r>1}{\chi_r\:odd}}T_{r/1}(B_{\chi_r})+\frac {b}{2}\sum_{\btop{r\DIV m,\, r>1}{\chi_r\: odd}}T_{r/1}\left(\sum_{\btop{d\DIV b,}{d>1}}\OV{\chi_r}(d)B_{\chi_r\psi_{0,d}}\right).
\EE
However, the interior sum vanishes here, as we have shown in \cite[p. 8]{Gi4}. Altogether, the second multiple sum on the right-hand side of (\ref{3.19}) equals
\BE
\label{3.24}
 -\frac{b(b-1)}{2}\sum_{\btop{r\DIV m,\, r>1}{\chi_r\:odd}}T_{r/1}(\BCHR).
\EE
Of course, the condition \BQ$r>1$\EQ can be omitted in this sum. In view of (\ref{3.20}) and (\ref{3.24}) we obtain
\begin{eqnarray}
\label{3.26}
  && \sum_{k=1}^{b-1}ku_{m,b,k}=-\frac{b}{m}\sum_{\btop{r\DIV m, r>1}{\chi_r\: even}}T_{r/1}\left(\sum_{d\DIV b}\frac{\OV{\chi}_r(d)}{\phi(d)}\sum_{\psi\in X_d^-}\OV{\psi}(p)\BCHRPS\BPSB\right)-\nonumber\\
  && \frac{b(b-1)}{2m}\sum_{\btop{r\DIV m}{\chi_r\: odd}}T_{r/1}(B_{\chi_r})+\frac Cm,
\end{eqnarray}
where we have omitted the condition \BQ$d>1$\EQ in the respective sum.

In view of (\ref{3.5}), we also have to evaluate $\sum_{k=1}^{b-1}u_{m,b,k}$. This evaluation follows the above pattern. The role of
\BD
  d\sum_{\psi\in X_d^-}\OV{\psi}(p)\BCHRPS\BPSB
\ED
is played by
\BD
  \sum_{\psi\in X_d^-}\OV{\psi}(p)\BCHRPS\sum_{\btop{j=1}{(j,d)=1}}^{d-1}\OV{\psi}(j),
\ED
The interior sum vanishes since $\OV{\psi}$ is not the principal character mod $d$. Accordingly,
\BE
\label{3.28}
  \sum_{k=1}^{b-1}u_{m,b,k}=-\frac{b-1}{m}\sum_{\btop{r\DIV m}{\chi_r\:odd}}T_{r/1}(\BCHR)+\frac{C_1}m,
\EE
with
\BD
  C_1=\sum_{k=1}^{b-1}\lfloor kp/b\rfloor =(b-1)(p-1)/2;
\ED
see \cite[Eq. (41)]{RaGr}; observe that here the analogue of (\ref{3.22}) occurs with the vanishing sum
\BD
  \sum_{\btop{d\DIV b,}{d>1}}\OV{\chi_r}(d)B_{\chi_r\psi_{0,d}}.
\ED
Now Eqs. (\ref{3.5}), (\ref{3.26}), and (\ref{3.28}) yield the assertion of the theorem.
\STOP

\bigskip
\centerline{\bf Competing interests and data availability}

\MN
The author declares that there are no competing interests. The paper has no associated data.


\MN
Institut f\"ur Mathematik \\
Universit\"at Innsbruck   \\
Technikerstr. 13/7        \\
A-6020 Innsbruck, Austria \\
Kurt.Girstmair@uibk.ac.at

\end{document}